\documentclass[a4paper,cleveref,autoref,nolineno]{socg-lipics-v2021}
\hideLIPIcs
\usepackage{graphicx}
\usepackage{color}
\usepackage{amsmath}
\usepackage{amssymb}
\usepackage{xspace}
\usepackage{epsfig}
\usepackage[dvipsnames]{xcolor}
\usepackage{soul}
\usepackage{xfrac}
\usepackage{textgreek}
\usepackage{mathtools}
\usepackage{nicematrix}
\usepackage{tikz} % for dunce hat

\usepackage{algorithm}
\usepackage{algorithmicx}
\usepackage{algpseudocode}
\usepackage[normalem]{ulem}

\makeatletter
\long\def\@makecaption#1#2{%
  \vskip\abovecaptionskip
  \sbox\@tempboxa{\small #1: #2}%
  \ifdim \wd\@tempboxa >\hsize
    \small #1: #2\par
  \else
    \global \@minipagefalse
    \hb@xt@\hsize{\hfil\box\@tempboxa\hfil}%
  \fi
  \vskip\belowcaptionskip}
\makeatother

\theoremstyle{plain}
\newtheorem*{namedthm}{\namedthmname}
\newcounter{namedthm}

\makeatletter
\newenvironment{named}[1]
  {\def\namedthmname{#1}%
   \refstepcounter{namedthm}%
   \namedthm\def\@currentlabel{#1}}
  {\endnamedthm}
\makeatother

\theoremstyle{definition}
\newaliascnt{procedure}{theorem}
\newtheorem{procedure}[procedure]{Procedure}
\aliascntresetthe{procedure}
\crefname{procedure}{Procedure}{Procedures}
\crefname{observation}{Observation}{Observations}
\theoremstyle{plain}

\newcommand {\mm}[1] {\ifmmode{#1}\else{\mbox{\(#1\)}}\fi}
\newcommand{\field}         {\mm{{\mathbb F}}}
\newcommand{\ZZ}            {\mm{{\mathbb Z}}}
\newcommand{\RR}            {\mm{{\mathbb R}}}
\newcommand{\card}[1]       {\mm{{\#}{#1}}}
\newcommand{\bmap}          {\mm{{\Delta}}}
\newcommand{\bmapp}         {\mm{{\Delta'}}}
\newcommand{\Cgroup}[1]     {\mm{{\sf C}_{#1}}}
\newcommand{\Hgroup}[1]     {\mm{{\sf H}_{#1}}}
\newcommand{\filter}        {\mm{{f}}}
\newcommand{\SH}[1]         {\mm{{\rm SH}{({#1})}}}
\newcommand{\MH}[1]         {\mm{{\rm MH}{({#1})}}}
\newcommand{\height}        {\mm{{\rm height}}}
\newcommand{\gsequence}     {\mm{\mathcal{V}}}
\newcommand{\quot}[2]       {\mm{{#1}/{#2}}}
\newcommand{\rest}[2]       {\mm{{#1}|_{#2}}}

\title{How far is a complex from admitting a perfect discrete Morse function?}
\titlerunning{How far is a complex from admitting a perfect discrete Morse function?}

\author{Bartosz Furmanek}{Instytut Matematyki, Uniwersytet Jagiello\'nski, Kraków, Poland}{bartosz.furmanek@doctoral.uj.edu.pl}{}{}

\author{Jakub Mazur}{Instytut Matematyki, Uniwersytet Jagiello\'nski, Kraków, Poland}{jakub.michal.mazur@student.uj.edu.pl}{}{}

\author{Manuel Soriano-Trigueros}{
	Departamento de Ciencias de la Computación e Inteligencia Artificial, Universidad de Sevilla, Seville, Spain }
{msoriano4@us.es}{https://orcid.org/0000-0003-2449-1433}{}

\authorrunning{Furmanek, Mazur, Soriano-Trigueros}

\Copyright{Furmanek, Mazur, Soriano-Trigueros}



\funding{\footnotesize
Research partially supported by NCN Grant OPUS 2025/57/B/ST1/00550.
}

\acknowledgements{The authors thank Marian Mrozek for motivating this research and for many insightful discussions. In particular, he proposed the first known example of a complex with Morse height greater than~$2$.}

\EventEditors{Hee-Kap Ahn, Michael Hoffmann, and Amir Nayyeri}
\EventNoEds{3}
\EventLongTitle{43rd International Symposium on Computational Geometry (SoCG 2027)}
\EventShortTitle{SoCG 2027}
\EventAcronym{SoCG}
\EventYear{2027}
\EventDate{June 21--25, 2027}
\EventLocation{Bengaluru, India}
\EventLogo{socg-logo}
\def\EventLogoHeight{43}
\SeriesVolume{}
\ArticleNo{}

\begin{document}

\maketitle

\begin{abstract}
  A perfect discrete Morse function on a complex has as few critical cells as its homology allows.
  We introduce the \emph{Morse height} of a Lefschetz complex: the minimal number of successive combinatorial gradients needed to reduce the complex, through Morse complexes, to a boundaryless one.
  Intuitively, the Morse height measures how far a complex is from admitting a perfect discrete Morse function.
  For instance, a complex with boundary admits such a function if and only if its Morse height is one.
  It is known that filters, a total order of the cells compatible with the face relation, induce a discrete Morse function whose gradient is formed by their shallow (also called apparent) pairs.
  Our main result is that the Morse height can always be computed using filters:
  it is the minimum, over all filters, of the number of rounds of cancelling all shallow pairs needed to obtain a boundaryless complex.
  Moreover, it suffices to consider filters in coupled form, a class of filters which makes exhaustive computations feasible for small complexes.
  As examples, we show that a regular CW decomposition of the dunce hat has Morse height two, give a small non-regular CW complex with Morse height three, and construct CW complexes of Morse height $n$ over $\mathbb{F}_p$ for every prime $p \geq 2n$.
\end{abstract}

\section{Introduction}
    Discrete Morse theory, introduced by Forman~\cite{For98,For98b}, allows us to study the topology of a cell complex through combinatorial Morse functions, in an analogous way to how classical Morse theory studies smooth manifolds.
    In this context, the simplest complexes are the ones that admit a \emph{perfect Morse function}~\cite{AFV12,BeLu14,JoPf06,LLT03},
    that is, complexes with a combinatorial gradient simplifying them to a homotopy equivalent complex whose number of cells equals the sum of its Betti numbers.
    Finding Morse functions with few critical cells is difficult: computing optimal Morse matchings is NP-hard~\cite{JoPf06}, and acyclic but non-collapsible complexes, such as the dunce hat, admit no perfect discrete Morse function~\cite{AFV12}.

    \smallskip
    In this work we take a homological perspective on Morse theory, which allows for a more flexible definition of a complex, namely Lefschetz complexes~\cite{HMMN14,Lef42,MrBa09}, and of simplification, namely cancellations~\cite{KaMroSlu98,MisNan13}.
    In this setting, we introduce the \emph{Morse height}, an invariant of the complex indicating how far it is from admitting a perfect Morse function: it is the minimal number of successive combinatorial gradients needed to reduce the complex to a boundaryless one, and it equals one exactly for complexes with boundary that admit a perfect Morse function.

    \smallskip
    The main contribution of this paper is that we do not need to consider all possible sequences of Morse functions on the complex to find its Morse height, but only a subset of \emph{filters}.
    By a filter we mean an injective function ordering the cells, that is, defining a filtration of the complex.
    The key concept for this result is that of shallow pairs~\cite{Bau21,DRS15,ELMS26}, which allow us to construct a combinatorial gradient from every filter.
    Cancelling all shallow pairs at once and repeating the process gives a sequence of gradients, whose length we call the \emph{height} of the filter.
    We prove that the Morse height of a complex is the minimal height of its filters (\cref{thm:main}), and that this minimum can be searched for among filters in \emph{eager coupled form} (\cref{thm:coupled}).
    This allows us to compute Morse height of small complexes. Additionally, we provide a complex with Morse height three (\cref{ex:kronecker}) and a procedure to construct complexes with Morse height $n$ for coefficients in a field with at least $2n$ elements.
    The results of Sections~\ref{sec:search} and~\ref{sec:arbitrary-height} are based on the Master's thesis~\cite{Maz26}; here they are revised and presented in article form for the first time.

    \smallskip\noindent\textbf{Related work.}
    Lefschetz complexes are based chain complexes, as in algebraic discrete Morse theory~\cite{JoWe09,Koz05,Sko06}; since a Morse complex is again of this kind, gradients can be applied repeatedly, and the Morse height is the minimal number of rounds needed to reach a boundaryless complex.
    Most previous work minimizes the number of critical cells of a single gradient, which is NP-hard~\cite{EgGo96,JoPf06}, hard to approximate~\cite{BaRa19}, but linear for $2$-manifolds~\cite{LLT03}; even collapsibility is NP-complete for $3$-dimensional complexes~\cite{Tan16}.
    Benedetti and Lutz~\cite{BeLu14} have also measured how complicated a triangulation is from a different perspective: using the discrete Morse vectors obtained by random collapses.
    The Morse height also answers a question in~\cite[Section~9.2]{ELMS26}, where the depth of a pair is the index of the layer that contains it (see \cref{sec:height}), and the authors ask whether there are Lefschetz complexes all of whose filters have pairs of depth greater than two.
    We show that the answer is positive.
    
    \smallskip\noindent\textbf{Outline.}
    \Cref{sec:background} recalls Lefschetz complexes, cancellations, discrete Morse theory and shallow pairs.
    \Cref{sec:height} defines the height of a filter and the Morse height, proves our main theorem, and computes the Morse height of the dunce hat.
    \Cref{sec:search} reduces the search space to filters in eager coupled form, provides an algorithm to generate them all, and describes a complex of Morse height three.
    \Cref{sec:arbitrary-height} gives a method to construct complexes with Morse height $n$ for coefficients in a field with at least $2n$ elements.
    \Cref{sec:conclusions} discusses open questions. 
    The appendix contains the proofs of some background lemmas.

\section{Background}\label{sec:background}

\subsection{Lefschetz complexes and cancellations}\label{sec:lefschetz}
	Let $\field$ be a field.
    A \emph{Lefschetz complex}~\cite{Lef42} is a triple $(X, \dim, \bmap)$, where $X$ is a finite set of \emph{cells}, $\dim \colon X \to \ZZ$, and the \emph{incidence map} $\bmap \colon X \times X \to \field$ satisfies $\bmap(x,y) \neq 0$ only if $\dim y = \dim x + 1$, and $\sum_{y \in X} \bmap(y,z) \bmap(x,y) = 0$ for all $z, x \in X$.
    If $\bmap(x,y) \neq 0$, then $x$ is a \emph{facet} of $y$ and $y$ a \emph{cofacet} of $x$.
	We write the arguments of $\bmap$ in this order so that $\bmap(x,y)$ is the entry in row $x$ and column $y$ of the matrix of $\partial$ with respect to the bases of $\Cgroup{}(X)$ given by the cells.
    We usually write $X$ and leave $\dim$ and $\bmap$ implicit.

    \smallskip
    The vector spaces $\Cgroup{p}(X)$ spanned by the $p$-cells, with $\partial y = \sum_{x} \bmap(x,y)\,x$, form a chain complex whose homology $\Hgroup{p}(X)$ has dimension $\beta_p$, the $p$-th \emph{Betti number}.
    We say that $X$ is \emph{boundaryless} if $\bmap = 0$,
    otherwise we say it has boundary.
    Since $\beta_p = \dim \Cgroup{p}(X) - \operatorname{rank} \partial_p - \operatorname{rank} \partial_{p+1}$, we have:
    \begin{remark}\label{rem:counting}
    In general, $\beta_p$ is smaller than or equal to the number of $p$-cells of $X$.
    Both values are equal for every $p$ if and only if $X$ is boundaryless.
    \end{remark}
    Lefschetz complexes (also called $S$-complexes \cite{MrBa09}, based chain complexes \cite{BaRo24}, or simply complexes \cite{Lef42, MisNan13}) can be seen as chain complexes with a fixed basis.
    Under these settings, a finite CW complex $Y$ induces a Lefschetz complex whose incidences are the cellular boundary coefficients, and whose homology is the singular homology of $Y$, see for example~\cite[Section~2.2]{Hat02}.
    If $Y$ is regular, then $\bmap(s,t) \neq 0$ if and only if $s$ is a facet of $t$ in $Y$, for any field.

    \smallskip
    The simplification operation used in this paper is the cancellation~\cite{KMM04,KaMroSlu98,MisNan13}, which can be seen as the analogue of an internal collapse~\cite{Fe26} for Lefschetz complexes.
    \begin{definition}\label{def:cancellation}
        Let $s$ be a facet of $t$.
        The \emph{cancellation} of $(s,t)$ produces the Lefschetz complex $\quot{X}{(s,t)}$ with cells $X \setminus \{s,t\}$, the restricted dimension, and incidences
        $\bmapp(x,y) = \bmap(x,y) - \bmap(s,t)^{-1}\, \bmap(s,y)\, \bmap(x,t)$.
    \end{definition}
    Cancellations induce chain homotopy equivalences; in particular, $\Hgroup{p}(\quot{X}{(s,t)}) \cong \Hgroup{p}(X)$ for all $p$~\cite{KaMroSlu98,MisNan13}.
    Note that if $\bmapp(x,y) \neq \bmap(x,y)$, then $s$ is a facet of $y$ and $x$ is a facet of $t$.

    \begin{figure}
        \centering
        \includegraphics[width=0.95\linewidth]{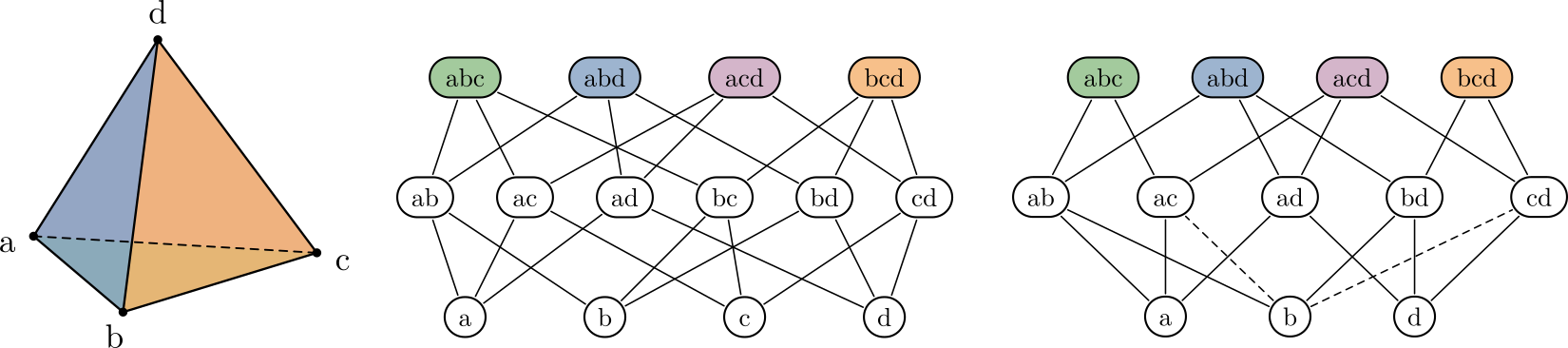}
        \caption{A simplicial complex of a hollow tetrahedron and its face relations in the middle. 
        The dimension and boundary relations of the cells directly define a Lefschetz complex.
        Right: the face relations after cancelling the pair $(c, bc)$ with new relations as dashed edges.
        The new complex is not simplicial (e.g. ab and ac have the same vertices), but it is still a Lefschetz complex.}
        \label{fig:hollow_tetrahedron}
    \end{figure}
\subsection{Discrete Morse theory on Lefschetz complexes}
    We adapt the concepts of discrete Morse theory~\cite{For98,For98b} to Lefschetz complexes, as in~\cite{ELMS26,MisNan13}.
    A \emph{vector} is a pair $(s,t)$ such that $s$ is a facet of $t$, and a \emph{combinatorial vector field} $V$ is a set of vectors such that every cell belongs to at most one of them; the cells in no vector are \emph{critical}.
    A \emph{regular path} is a sequence of cells $x_0, \ldots, x_n$ such that, for each $i$, either $(x_i,x_{i+1}) \in V$, or $x_{i+1}$ is a facet of $x_i$ and $(x_{i+1}, x_i) \notin V$.
    $V$ is a \emph{combinatorial gradient} if every regular path with $x_0 = x_n$ is trivial ($n = 0$).
    A \emph{discrete Morse function} for $V$ is a map $g \colon X \to \RR$ with $g(x) \geq g(y)$ if $(x,y) \in V$, and $g(x) < g(y)$ if $x$ is a facet of $y$ and $(x,y) \notin V$.
    A combinatorial vector field admits a discrete Morse function if and only if it is a combinatorial gradient~\cite{For98,Knudson15}.
    \begin{theorem}[\cite{MisNan13},{\cite[Theorem~4.6]{ELMS26}}]\label{thm:morse-complex}
        Let $V$ be a combinatorial gradient of $X$.
        The vectors of $V$ can be cancelled one after the other in any order, and the resulting Lefschetz complex, the \emph{Morse complex} $\quot{X}{V}$, does not depend on that order.
        Its cells are the critical cells of $V$, and $\Hgroup{p}(\quot{X}{V}) \cong \Hgroup{p}(X)$.
        The incidence between critical cells $y$ and $x$ is $\sum_{\pi} \nu(\pi)$, where $\pi = (x_0, \ldots, x_n)$ ranges over the regular paths from $x_0 = y$ to $x_n = x$, and $\nu(\pi) = \prod_{i=1}^n \nu_i$ with $\nu_i = -\bmap(x_{i-1},x_i)^{-1}$ if $(x_{i-1}, x_i) \in V$ and $\nu_i = \bmap(x_i,x_{i-1})$ otherwise. In particular, the incidence is zero unless $\dim y = \dim x + 1$.
    \end{theorem}
    A discrete Morse function, or its gradient $V$, is \emph{perfect} if the number of critical $p$-cells equals $\beta_p$ for every $p$.
    By \cref{thm:morse-complex} and \cref{rem:counting}, $V$ is perfect if and only if $\quot{X}{V}$ is boundaryless.
    If $X$ is the Lefschetz complex of a regular CW complex $Y$, its gradients are exactly the acyclic matchings on the face poset of $Y$, as in Forman~\cite{For98}.

\subsection{Filters and shallow pairs}\label{sec:filters}
    A \emph{filter} is an injective map $\filter \colon X \to \RR$ such that $\filter(s) < \filter(t)$ whenever $s$ is a facet of $t$.
    It induces a total order $\leq_\filter$ on $X$.
    For some results, we may only care about $\leq_\filter$ and not about the values of $f$; in such case, we define the filter by a sequence of cells.
    For a Lefschetz complex $X'$ whose cells are cells of $X$, we write $\rest{\filter}{X'}$ for the restriction of $\filter$ to the cells of $X'$.
    \begin{definition}[\cite{DRS15,Bau21,ELMS26}]
        A pair $(s,t)$ is \emph{shallow} for $\filter$ if $s$ is the facet of $t$ with the highest value of $\filter$, and $t$ is the cofacet of $s$ with the lowest value of $\filter$.
        We call $s$ its \emph{birth cell} and $t$ its \emph{death cell}, and write $\SH{\filter}$ for the set of shallow pairs.
    \end{definition}
    Shallow pairs are also defined as \emph{close pairs} in~\cite{DRS15} and \emph{apparent pairs} in~\cite{Bau21}.
    \Cref{ex:dunce-hat} illustrates them.
    Setting $\filter'(t) \coloneqq \filter(s)$ for every $(s,t) \in \SH{\filter}$ turns $\filter$ into a discrete Morse function, $\filter'$, which gives the first part of the following result.
    For the second part, if $X$ has boundary, take the first cell $t$ in $\leq_\filter$ that has a facet, and its last facet $s$.
    \begin{proposition}[\cite{DRS15},{\cite[Propositions~5.9 and~5.11]{ELMS26}}]\label{pro:shallow-gradient}
        $\SH{\filter}$ is a combinatorial gradient of $X$, and it is non-empty if $X$ is not boundaryless.
    \end{proposition}
    Hence, using shallow pairs, filters can be seen as a non-trivial subclass of Morse functions.
    However, not every Morse function induces the same combinatorial gradient as a set of shallow pairs.
    For example, consider an edge with two vertices, $X = \{ a, b, ab \}$.
    In this case, the trivial gradient $V = \emptyset$ cannot be expressed using shallow pairs, since any possible filter has at least one.
    This does not happen for optimal gradients: as we will see, every perfect gradient is the set of shallow pairs of some filter.
    \begin{figure}
        \centering
        \includegraphics[width=0.70\linewidth]{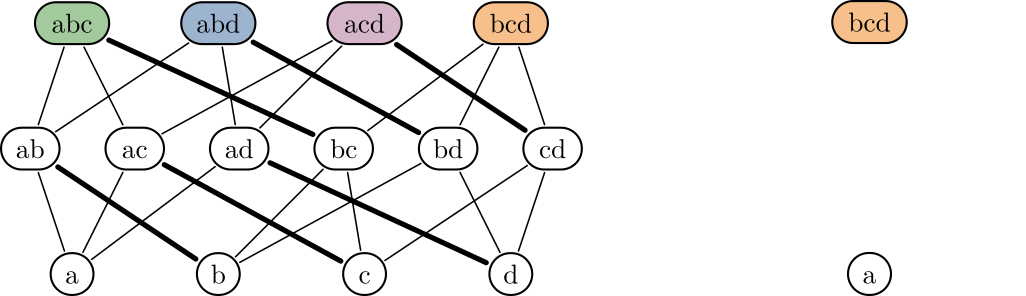}
        \caption{Consider the complex of \cref{fig:hollow_tetrahedron} with a filter ordering its cells first by dimension, then by alphabetical order. 
        Left: its facet relations with highlighted shallow pairs.
        Right: the complex obtained after cancelling the gradient.
        In this case, shallow pairs define a perfect Morse gradient.
        }
        \label{fig:placeholder}
    \end{figure}
\subsection{Cancelling shallow pairs}\label{sec:shallow}
    The following lemmas collect the properties of cancellations of shallow pairs that we need.
    They follow from \cite{ELMS26}; we prove them in Appendix~\ref{app:proofs} to keep the paper self-contained.
    \begin{lemma}[proof of Proposition~5.11 in \cite{ELMS26}]\label{lem:diamond}
    Let $r$ be a facet of $s$ and $s$ a facet of $t$.
    \begin{enumerate}[(1)]
        \item If $(s,t) \in \SH{\filter}$, there is a cofacet $u \neq s$ of $r$ that is a facet of $t$, and $r <_\filter u <_\filter s$.
        \item If $(r,s) \in \SH{\filter}$, there is a cofacet $u \neq s$ of $r$ that is a facet of $t$, and $s <_\filter u <_\filter t$.
    \end{enumerate}
    \end{lemma}
    
    \begin{lemma}[\cite{ELMS26}]\label{lem:two-pairs}
        Let $\filter$ be a filter of $X$ and $\varphi = (s,t) \in \SH{\filter}$. Then:
        \begin{enumerate}[(1)]
            \item $\rest{\filter}{\quot{X}{\varphi}}$ is a filter of $\quot{X}{\varphi}$.
        \end{enumerate}
        If, moreover, $\psi = (a,b) \in \SH{\filter}$ and $\psi \neq \varphi$, then:
        \begin{enumerate}[(1)]\setcounter{enumi}{1}
            \item $\varphi$ and $\psi$ have no common cell;
            \item $\psi$ is a shallow pair of $\rest{\filter}{\quot{X}{\varphi}}$; and
            \item cancelling $\varphi$ and then $\psi$ gives the same complex as cancelling $\psi$ and then $\varphi$.
        \end{enumerate}
    \end{lemma}
    
    A sequence $(\varphi_1, \ldots, \varphi_k)$ of pairs of cells is a \emph{shallow sequence} of $(X,\filter)$ if each $\varphi_i$ is a shallow pair of $\filter$ restricted to $X_{i-1}$, where $X_0 = X$ and $X_i = \quot{X_{i-1}}{\varphi_i}$.
    By \cref{lem:two-pairs}(1), $\filter$ restricts to a filter of each $X_i$.
    \begin{lemma}[Corollary~6.10 and Lemma~6.12 in \cite{ELMS26}]\label{lem:exchange}
        Let $\alpha$ and $\beta$ be shallow sequences of $(X, \filter)$ whose sets of pairs $A$ and $B$ satisfy $A \subseteq B$.
        Then there exists a shallow sequence of $(X,\filter)$ formed by $\alpha$ followed by an ordering of $B \setminus A$, which ends at the same complex as $\beta$.
        In particular, the complex obtained from a shallow sequence only depends on its set of pairs $B$; we denote it by $\quot{X}{B}$.
    \end{lemma}
    The following lemma allows us to cancel all shallow pairs of a filter at once.
    \begin{lemma}[Lemma~6.1 in \cite{ELMS26}]\label{lem:shallow-gradient}
        Let $V \subseteq \SH{\filter}$. Every ordering of $V$ is a shallow sequence, $\quot{X}{V}$ is the Morse complex of $V$, $\rest{\filter}{\quot{X}{V}}$ is a filter, and $\SH{\filter} \setminus V \subseteq \SH{\rest{\filter}{\quot{X}{V}}}$.
    \end{lemma}

    Thanks to \Cref{lem:shallow-gradient}, we can cancel all shallow pairs of a filter and iterate.
    Inspired by Section 6.2 in \cite{ELMS26}, we define the following procedure.
    \begin{procedure}\label{proc:layers}
        Let $(X_0, \filter_0) \coloneqq (X, \filter)$.
        While $X_i$ is not boundaryless, let $X_{i+1} \coloneqq \quot{X_i}{\SH{\filter_i}}$ and $\filter_{i+1} \coloneqq \rest{\filter}{X_{i+1}}$.
    \end{procedure}
    By \cref{pro:shallow-gradient}, $\SH{\filter_i} \neq \emptyset$ at every step, so the procedure stops at a boundaryless complex $X_m$, after a polynomial number of operations.
    We call $\SH{\filter_0}, \ldots, \SH{\filter_{m-1}}$ the \emph{layers} of $\filter$; they are pairwise disjoint sets of pairs of cells of $X$.
    \begin{definition}
        The \emph{height} of $\filter$, denoted $\height(\filter)$, is the number of layers of $\filter$.
        A filter is \emph{flat} if $\height(\filter) \leq 1$, that is, if cancelling $\SH{\filter}$ gives a boundaryless complex.
    \end{definition}
    There are interesting connections with other concepts in computational topology.
    For those familiar with persistent homology, the pairs of cells in the layers $\SH{\filter_0}, \ldots, \SH{\filter_{m-1}}$ are the birth-death pairs of $\filter$ \cite{ELZ02}. 
    In addition, $\height(\filter)$ is precisely the height (as defined in order theory) of the depth poset of $\filter$.
    These facts are not needed to follow the article, however, the interested reader can refer to \cite{ELMS26} for a detailed study.
\section{The Morse height}\label{sec:height}
    Recall from \cref{sec:filters} that filters induce a subclass of Morse functions with gradient $\SH{\filter}$.
    With this in mind, the height of a filter tells us how far it is from inducing a perfect Morse function.
    We define a similar notion to measure how far a complex is from admitting a perfect Morse function.
    \begin{definition}\label{def:terminal}
        A sequence $\gsequence = (V_0, \ldots, V_{m-1})$ is a \emph{terminal sequence} of $X$ of length $m$ if there are Lefschetz complexes $X^0 = X, X^1, \ldots, X^m$ such that $V_i$ is a combinatorial gradient of $X^i$, $X^{i+1} = \quot{X^i}{V_i}$, and $X^m$ is boundaryless.
        The \emph{Morse height} $\MH{X}$ is the minimal length of a terminal sequence of $X$.
    \end{definition}
    Thus $\MH{X} = 0$ if and only if $X$ is boundaryless, and, by \cref{thm:morse-complex}, a complex admits a perfect Morse function if and only if $\MH{X} \leq 1$.
    \begin{remark}
        The Morse height depends on \field: for the CW complex decomposition of the real projective plane with one cell $v$, $e$, $\ell$ in each dimension, $\partial \ell = 2e$, so $\MH{X} = 0$ over $\field_2$ and $\MH{X} = 1$ over $\field_3$.
    \end{remark}
    Since the layers of a filter form a terminal sequence, we get:
    \begin{lemma}\label{lem:height-inequality}
        For every filter $\filter$ of $X$, $\MH{X} \leq \height(\filter)$.
    \end{lemma}
    Surprisingly, there is always a filter for which equality holds.
    \begin{theorem}\label{thm:main}
        Let $(V_0, \ldots, V_{m-1})$ be a terminal sequence of $X$.
        There is a filter $h$ of $X$ with $\height(h) \leq m$ whose layers partition $V_0 \cup \cdots \cup V_{m-1}$.
        In particular,
        $\displaystyle \MH{X} = \min_{\filter} \height(\filter)$, where $\filter$ ranges over all filters of $X$.
    \end{theorem}
    The following lemma is the main step in the proof of \cref{thm:main}.
    
    \begin{lemma}\label{lem:compatible}
    Let $X$ be a Lefschetz complex and $h$ a filter with $n \coloneqq \height(h)$.
    Let $(V_0, \ldots, V_{m-1})$ be a terminal sequence of $X$ with complexes $X^0 \coloneqq X, X_i \coloneqq \quot{X_{i-1}}{V_{i-1}}$, and associated filters $\mathfrak{h}^i = \rest{h}{X^i}$ such that $V_i \subseteq \SH{\mathfrak{h}^i}$.
    Then, $n \leq m$, and if $h_i$ are as in \cref{proc:layers}, $\SH{h_0} \cup \cdots \cup \SH{h_{n-1}} = V_0 \cup \cdots \cup V_{m-1}$.
    \end{lemma}
    \begin{proof}
        Using $V_i \subseteq \SH{\mathfrak{h}^i}$ and \cref{lem:shallow-gradient}, every ordering of $V_i$ is a shallow sequence of $(X^i, \mathfrak{h}^i)$.
        Hence, any ordering of $V_0$, followed by any ordering of $V_1$, and so on, is a shallow sequence of $(X,h)$ through $X^1, \ldots, X^m$.
        Following Procedure~\ref{proc:layers}, 
        let $Y_0 \coloneqq X$, $h_i = \rest{h}{Y_i}$ and $Y_i \coloneqq \quot{Y_{i-1}}{\SH{h_{i-1}}}$.
        Note that $h_i$ may be different from $\mathfrak{h}^i$ since the former lives in $Y_i$ and the latter in $X_i$. 
        For the rest of the proof, we set $S_i \coloneqq \SH{h_i}$, assume that $h$ has n layers and fix $S_k = \emptyset$ for $k \geq n$.

        \smallskip
        Let $T_k \coloneqq S_0 \cup \cdots \cup S_{k-1}$, $U_k \coloneqq V_0 \cup \cdots \cup V_{k-1}$, and observe that $Y_k = \quot{X}{T_k}$.
        By \cref{lem:shallow-gradient}, any ordering of $\SH{h_0}$, followed by any ordering of $\SH{h_1}$, and so on up to $\SH{h_{k-1}}$, orders the pairs of $T_k$ as a shallow sequence of $X$.

        \smallskip
        We claim that $U_k \subseteq T_k$ for all $k \leq m$. 
        This is true for $k = 1$, since $U_1 = V_0 \subseteq \SH{h} = S_0 = T_1$ since $V_i \subseteq \SH{\mathfrak{h}^i}$.
        Assume $U_k \subseteq T_k$ for some $k < m$.
        By \cref{lem:exchange}, there is a shallow sequence of $(X,h)$ formed by an ordering of $U_k$, which ends at $X^k$, followed by an ordering $(\psi_1, \ldots, \psi_r)$ of $T_k \setminus U_k$, which ends at $Y_k$.
        Let $\varphi \in V_k \setminus T_k$. 
        Using $V_i \subseteq \SH{\mathfrak{h}^i}$, $\varphi$ is shallow in $X^k$.
        Since $\varphi \neq \psi_j$ for all $j$, \cref{lem:two-pairs}(3) shows inductively that $\varphi$ remains shallow after cancelling $\psi_1, \ldots, \psi_j$, so $\varphi \in \SH{h_k} = S_k$.
        Hence $V_k \subseteq T_k \cup S_k = T_{k+1}$, and therefore $U_{k+1} \subseteq T_{k+1}$.
        
        For $k = m$, every cell not in $X^m$ belongs to a pair in $U_m \subseteq T_m$, so the cells of $Y_m$ form a subset of $X^m$.
        Since cancellations preserve homology, the total dimension of the homology of $Y_m$ equals that of $X^m$, which is $\card{X^m}$ because $X^m$ is boundaryless.
        By \cref{rem:counting}, $Y_m$ has exactly the cells of $X^m$ and is boundaryless. Hence $n \leq m$, and $T_m$, which covers exactly the cells outside $X^m$ with disjoint pairs, equals $U_m$.
    \end{proof}

    \begin{proof}[Proof of \cref{thm:main}]
        Let $(V_0, \ldots, V_{m-1})$ be a terminal sequence with complexes $X^0, \ldots, X^m$ as in \cref{def:terminal}, and let $C$ be the set of cells of $X^m$.
        If $m = 0$, every filter has height $0$, so we assume $m \geq 1$.
        The cells of $X^i$ are those of $C$ and those of the vectors in $V_i, \ldots, V_{m-1}$, and every cell outside $C$ belongs to exactly one vector of exactly one $V_i$.
        For every dimension $d$ and $0 \leq i \leq m-1$, let $C_d$ be the set of $d$-cells of $C$, $B^i_d$ the set of $d$-cells $s$ with $(s,t) \in V_i$ for some $t$, and $D^i_d$ the set of $(d+1)$-cells $t$ with $(s,t) \in V_i$ for some $s$.
        For cells $x, y$ of $X^i$, write $x \sqsubseteq^i y$ if there is a regular path of $V_i$ in $X^i$ from $y$ to $x$.
        This relation is reflexive and transitive, and it is antisymmetric because $V_i$ is a combinatorial gradient of $X^i$.
        We list the cells of $B^i_d$ and of $D^i_d$ following a linear extension of $\sqsubseteq^i$, and those of $C_d$ in any order.

        \smallskip
        We construct $h$ as follows.
        The filter $h$ lists the cells of $X$ by increasing dimension, and the $d$-cells in the order
        \[
            D^0_{d-1}, \; D^1_{d-1}, \; \ldots, \; D^{m-1}_{d-1}, \; C_d, \; B^{m-1}_{d}, \; \ldots, \; B^1_{d}, \; B^0_{d}.
        \]
        Since incidences only relate cells of consecutive dimensions, $h$ is a filter of $X$ and $\mathfrak{h}^i \coloneqq \rest{h}{X^i}$ is a filter of $X^i$.
        In $\mathfrak{h}^i$, the $d$-cells appear in the order $D^i_{d-1}, \ldots, D^{m-1}_{d-1}, C_d, B^{m-1}_{d}, \ldots, B^i_{d}$. 

        \smallskip
        The next step is to prove that, for every $0 \leq i \leq m-1$, $V_i \subseteq \SH{\mathfrak{h}^i}$.
        Let $(s,t) \in V_i$, so $s \in B_d^i$ and $t \in D_d^i$ for some $d$, and $s$ is a facet of $t$ in $X^i$.
        Let $x \neq s$ be a facet of $t$ in $X^i$. If $x \notin B_d^i$, then $x$ precedes every cell of $B_d^i$ in $\mathfrak{h}^i$, so $h(x) < h(s)$.
        If $x \in B_d^i$, then $(x,t) \notin V_i$, so $s, t, x$ is a regular path, $x \sqsubseteq^i s$, and $h(x) < h(s)$.
        Similarly, let $y \neq t$ be a cofacet of $s$ in $X^i$. If $y \notin D_d^i$, then $y$ succeeds every cell of $D_d^i$ in $\mathfrak{h}^i$, so $h(t) < h(y)$.
        If $y \in D_d^i$, then $(s,y) \notin V_i$, so $y, s, t$ is a regular path, $t \sqsubseteq^i y$, and $h(t) < h(y)$.

        \smallskip
        Hence, $h$ satisfies the hypothesis of \cref{lem:compatible}, which gives the first statement.
        Applying it to a terminal sequence of length $\MH{X}$ gives a filter with height at most $\MH{X}$, and \cref{lem:height-inequality} gives the equality.
    \end{proof}
    \Cref{thm:main} tells us that, to find the shortest terminal sequences, it is enough to study filters.
    The first consequence is the equivalence between perfect Morse functions and flat filters.
    Recall that a regular CW complex is \emph{collapsible} if it can be reduced to a point by elementary collapses, which remove a cell together with a free face~\cite{Barmak11}.
    \begin{corollary}\label{cor:flat}
        A Lefschetz complex admits a perfect Morse function if and only if it admits a flat filter.
        If $X$ is the Lefschetz complex of a regular CW complex $Y$, then $Y$ is collapsible if and only if $X$ admits a (flat) filter $\filter$ with exactly one cell not in a shallow pair of $\filter$.
    \end{corollary}
    \begin{proof}
        A gradient $V$ is perfect if and only if $(V)$ is a terminal sequence, so $X$ admits a perfect Morse function if and only if $\MH{X} \leq 1$, which by \cref{thm:main} happens if and only if $X$ admits a flat filter.
        By Forman's collapse theorem~\cite{For98}, $Y$ is collapsible if and only if it has an acyclic matching with exactly one critical cell, that is, a gradient $V$ of $X$ such that $\quot{X}{V}$ is a single cell, which is then boundaryless.
        If such a $V$ exists, \cref{thm:main} applied to $(V)$ gives a filter $h$ whose only layer is $\SH{h} = V$.
        Conversely, if $\filter$ is a filter with exactly one cell outside the pairs of $\SH{\filter}$, then $\filter$ is flat and $V = \SH{\filter}$ is such a gradient.
    \end{proof}

    \begin{figure}[t]
        \centering
        \includegraphics[width=0.5\textwidth]{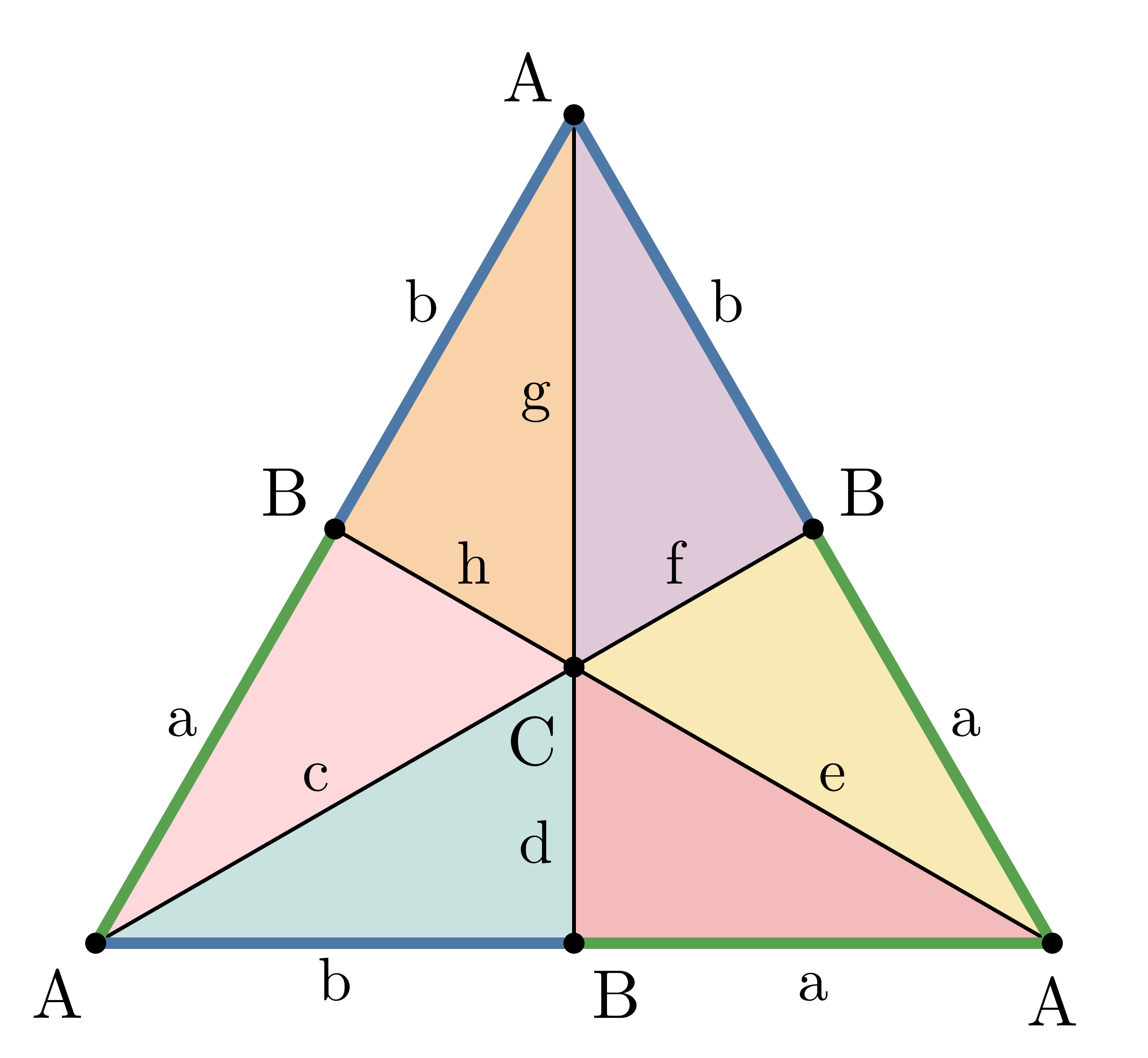}
        \caption{A regular CW decomposition of the dunce hat, drawn as a triangle whose sides are identified according to the labels. It has three $0$-cells $A, B, C$, eight $1$-cells $a, \ldots, h$, and six $2$-cells, each named after its edges; for instance, $ach$ is the triangle with edges $a$, $c$ and $h$.}
        \label{fig:dunce-hat}
    \end{figure}

    \begin{example}\label{ex:dunce-hat}
        Let $X$ be the Lefschetz complex over $\field_2$ of the regular CW complex homeomorphic to the dunce hat in \cref{fig:dunce-hat}.
        Every vertex and every edge is a facet of at least two cells, so there is no free face and the dunce hat is not collapsible.
        Since $X$ is acyclic, a flat filter $\filter$ would leave exactly one cell outside the pairs of $\SH{\filter}$, and the dunce hat would be collapsible by \cref{cor:flat}. Hence $\MH{X} \geq 2$.
        Consider the filter
        $A, B, b, C, c, d, bcd, a, e, ade, f, aef, g, bfg, h, bgh, ach$.
        Its first layer is formed by the shallow pairs
        $(B, b)$, $(C, c)$, $(d, bcd)$, $(e, ade)$, $(f, aef)$, $(g, bfg)$, $(h, bgh)$.
        After cancelling the first layer, the remaining cells are the critical cells $A$, $a$ and $ach$ of its gradient.
        By \cref{thm:morse-complex}, their incidences count regular paths modulo $2$: from $a$ to $A$ there are two paths, $a, A$ and $a, B, b, A$, so the new incidence is $0$; from $ach$ to $a$ there are three paths, namely $ach, a$ and
        \[
            ach, h, bgh, g, bfg, f, aef, a \quad \text{and} \quad ach, h, bgh, g, bfg, f, aef, e, ade, a,
        \]
    so the new incidence is $1$.
    Thus $(a, ach)$ is the only shallow pair of the second step.
    Cancelling it gives a boundaryless complex, so the height of the filter is two and $\MH{X} = 2$.
    \end{example}

\section{Exhaustive search of Morse height}\label{sec:search}

    The corollary in the previous section only tell us that the Morse height distinguishes complexes of Morse height at most one, which admit a perfect Morse function, from those of greater height, which do not.
    Our claim is that the Morse height goes beyond this binary distinction.
    To find complexes with different Morse heights, we compute the minimal height over the space of filters, which is only feasible if we reduce this space as much as possible.
    The following moves do not change the layers, and hence the height, of a filter.
    \begin{proposition}\label{pro:moves}
        Let $\filter$ be a filter of $X$.
        \begin{enumerate}[(1)]
            \item If $g$ is a filter such that $\filter(x) < \filter(y) \iff g(x) < g(y)$ for all cells $x,y$ of the same dimension, then $\filter$ and $g$ have the same layers, in particular $\SH{g} = \SH{\filter}$.
            \item Let $(a,b)$ be, among the shallow pairs of $\filter$ whose cells are not consecutive in $\leq_\filter$, the one with the smallest $\filter(a)$, and let $g$ be obtained from $\leq_\filter$ by moving $b$ to the position just after $a$.
            Then $g$ is a filter, $\SH{g} = \SH{\filter}$, and $\filter$ and $g$ have the same layers.
        \end{enumerate}
    \end{proposition}
   \begin{proof}
        (1) Let $s$ be a facet of $t$.
        The facets of $t$ have the same dimension as $s$, and the cofacets of $s$ have the same dimension as $t$, so $(s,t)$ is shallow for $\filter$ if and only if it is shallow for $g$.
        Hence both filters have the same first layer $V$.
        Cancellations do not change the dimension of the cells, and by \cref{lem:shallow-gradient} the restrictions of $\filter$ and $g$ to $\quot{X}{V}$ are filters, so they also satisfy the hypothesis of (1).
        By induction on the number of cells, $\filter$ and $g$ have the same layers.

        \smallskip
        (2) By construction, $x <_g y \iff x <_\filter y$ for $x, y \neq b$, and $b <_g x \iff a <_\filter x$ for every $x \notin \{a,b\}$.
        To see that $g$ is a filter, let $s$ be a facet of $t$.
        If $s, t \neq b$, then $s <_g t$.
        If $s = b$, then $a <_\filter b <_\filter t$, so $b <_g t$.
        If $t = b$ and $s \neq a$, then $s <_\filter a$ because $(a,b)$ is shallow for $\filter$, so $s <_g a <_g b$.
        In addition $(a,b) \in \SH{g}$, since $a$ is a facet of $b$ and immediately precedes it.

        \smallskip
		  Now let $(s,t) \neq (a,b)$ be shallow for $\filter$.
        Then, $\{s,t\} \cap \{a,b\} = \emptyset$ by \cref{lem:two-pairs}(2), since $(a,b)$ is shallow for both filters.
        As $\filter$ and $g$ agree in order on $X \setminus \{b\}$, the conditions for $(s,t)$ to be shallow can only differ when comparing $t$ with $b$, if $b$ is a cofacet of $s$, or $s$ with $b$, if $b$ is a facet of $t$; by dimension, at most one of these happens.
        Likewise if $(s,t) \in \SH{g}$.

        \smallskip
        Assume that $b$ is a cofacet of $s$.
        Since $s \neq a$ is a facet of $b$, we have $s <_\filter a$, and $t <_g b \iff t <_\filter a$.
        If $(s,t) \in \SH{\filter}$, then $t <_\filter b$.
        If we had $a <_\filter t$, then $s <_\filter a <_\filter t$, so $(s,t)$ would be a shallow pair whose cells are not consecutive with $\filter(s) < \filter(a)$, contradicting the choice of $(a,b)$.
        Hence $t <_\filter a$, so $t <_g b$ and $(s,t) \in \SH{g}$.
        Conversely, if $(s,t) \in \SH{g}$, then $t <_g b$, so $t <_\filter a <_\filter b$ and $(s,t) \in \SH{\filter}$.

        \smallskip
        Assume that $b$ is a facet of $t$, so that $b <_g s \iff a <_\filter s$.
        If $(s,t) \in \SH{\filter}$, then $a <_\filter b <_\filter s$, so $b <_g s$ and $(s,t) \in \SH{g}$.
        Conversely, let $(s,t) \in \SH{g}$, so that $b <_g s$ and $a <_\filter s$; we show that $b <_\filter s$.
        Suppose instead $s <_\filter b$.
        Since $(a,b)$ is shallow for $\filter$ and $b$ is a facet of $t$, \cref{lem:diamond}(2) gives a cofacet $z \neq b$ of $a$ that is a facet of $t$, with $b <_\filter z$.
        If $z = s$, this contradicts $s <_\filter b$.
        Otherwise $z <_g s$, because $(s,t)$ is shallow for $g$, so $z <_\filter s$ and $b <_\filter z <_\filter s$, again a contradiction.

        \smallskip
        Lastly, since $b \notin \quot{X}{V}$, and $\filter$ and $g$ induce the same order on $X \setminus \{b\}$, they have the same restriction to $\quot{X}{V}$, hence the same layers.
    \end{proof}
    By the first move, sorting the cells of a filter by dimension does not change its height. If we denote by $X(d)$ the set of $d$-cells of $X$, this reduces the bound on the size of the search space from $\card{X}!$ to $\prod_d \card{X(d)}!$.
    The second move allows us to reduce the combinations further.
    We introduce another move that reduces the height of the filter, helping us to find the minimum.

    \begin{lemma}\label{lem:pair-forward}
        Let $\filter$ be a filter of $X$ such that the two cells of each pair of $\SH{\filter}$ are consecutive in $\leq_\filter$.
        Let $c$ be a cell in no pair of $\SH{\filter}$, and let $P$ be the set of cells $x$ with $x <_\filter c$.
        Let $(s,t) \in \SH{\filter}$ with $c <_\filter s$ be such that every facet of $s$ is in $P$ and every facet of $t$ is in $P \cup \{s\}$.
        Let $g$ be obtained from $\leq_\filter$ by moving $s$ and $t$, in this order, to the position immediately before $c$.
        Then $g$ is a filter, $\SH{\filter} \subseteq \SH{g}$, and $\height(g) \leq \height(\filter)$.
    \end{lemma}
    \begin{proof}
        The orders $\leq_\filter$ and $\leq_g$ only differ in the relative position of $s$ and $t$ with respect to the cells $z$ with $c \leq_\filter z <_\filter s$, none of which is in $P$.
        Such a cell $z$ is not a facet of $s$ or $t$ by hypothesis, and it is not a cofacet of $s$ or $t$ because $z <_\filter s <_\filter t$; hence $g$ is a filter.
        The pair $(s,t)$ is shallow for $g$,
        since $s$ is a facet of $t$ and they are still consecutive in $\leq_g$.

        \smallskip
        Let $(x,y) \in \SH{\filter}$ be different from $(s,t)$, so that $\{x,y\} \cap \{s,t\} = \emptyset$ by \cref{lem:two-pairs}(2).
        We will use the following implication: if $x \in P$, then $y \in P$, because $y$ immediately follows $x$ and $x \leq_\filter c$.
        Whether $(x,y)$ is shallow only depends on the relative order of the facets of $y$ and of the cofacets of $x$, so it can only differ for $\filter$ and $g$ if $s$ or $t$ is a facet of $y$ or a cofacet of $x$.
        In the first case $y \notin P$, since necessarily $s <_\filter y$. 
        Hence, $x \notin P$, and $s, t <_g x$ as in $\leq_\filter$.
        In the second case $x$ is a facet of $s$ or of $t$ and $x \neq s$, so $x \in P$; hence $y \in P$, and $y <_g s, t$ as in $\leq_\filter$.
        Therefore $(x,y) \in \SH{g}$, and $\SH{\filter} \subseteq \SH{g}$.

        \smallskip
        Let $m \coloneqq \height(\filter)$, and let $X_0 = X, X_1, \ldots, X_m$ and $\filter_0, \ldots, \filter_{m-1}$ be the complexes and filters of \cref{proc:layers} for $\filter$.
        Then $(V_0, \ldots, V_{m-1})$ with $V_i \coloneqq \SH{\filter_i}$ is a terminal sequence of $X$ with complexes $X_0, \ldots, X_m$.
        We apply \cref{lem:compatible} to it and to $h \coloneqq g$, so $\mathfrak{h}^i = \rest{g}{X_i}$.
        For $i = 0$, $V_0 = \SH{\filter} \subseteq \SH{g} = \SH{\mathfrak{h}^0}$.
        For $i \geq 1$, $s$ and $t$ are not cells of $X_i$ because $(s,t) \in V_0$, and $\filter$ and $g$ induce the same order on $X \setminus \{s,t\}$, so $\mathfrak{h}^i$ induce the same relative order as $\filter_i$ and $V_i = \SH{\mathfrak{h}^i}$.
        By \cref{lem:compatible}, $\height(g) \leq m = \height(\filter)$.
    \end{proof}
    We use moves from \cref{pro:moves} and \cref{lem:pair-forward} to reduce the space of filters.
    \begin{definition}\label{def:coupled}
    A filter $\filter$ is in \emph{coupled form} if
        \begin{enumerate}[(1)]
            \item the two cells of each pair in $\SH{\filter}$ are consecutive in $\leq_\filter$;
            \item the cells that are not death cells of pairs in $\SH{\filter}$ are sorted by dimension in $\leq_\filter$; and
        \end{enumerate}
        In addition, it is in \emph{eager coupled form} if it also satisfies,
        \begin{enumerate}[(1)]\setcounter{enumi}{2}
            \item if $c$ is a cell in no pair of $\SH{\filter}$ and $P$ is the set of cells $x$ with $x <_\filter c$, there is no $(s,t) \in \SH{\filter}$ with $c <_\filter s$ and $\dim s = \dim c$ such that every facet of $s$ is in $P$ and every facet of $t$ is in $P \cup \{s\}$.
        \end{enumerate}
    \end{definition}
    
    \begin{theorem}\label{thm:coupled}
        For every filter $\filter$ there is a filter $\filter^*$ in eager coupled form with $\height(\filter^*) \leq \height(\filter)$.
        In particular, $\MH{X}$ is the minimal height of a filter of $X$ in eager coupled form.
    \end{theorem}
    \begin{proof}
First, sorting cells by dimension and then by $\filter$ preserves layers by \cref{pro:moves}(1).
    Repeatedly applying the second move of \cref{pro:moves} to nonconsecutive shallow pairs makes them consecutive; finiteness terminates the procedure with a filter in coupled form.

    \smallskip
    Now assume $\filter$ is in coupled form, and order such filters lexicographically by $(\card{\SH{\filter}}, \sigma(\filter))$, where $\sigma(\filter)$ sums the $\leq_\filter$-positions of cells outside $\SH{\filter}$.
    Since both entries are bounded integers, a maximal pair exists.
    While (3) fails, we replace $\filter$ by a filter in coupled form with no greater height and a strictly larger pair, eventually reaching a filter in eager coupled form.

    \smallskip
    If (3) fails for $c$ and $(s,t)$, set $k \coloneqq \dim c = \dim s$ and let $g$ be the filter of \cref{lem:pair-forward}, so $\height(g) \leq \height(\filter)$ and $\SH{\filter} \subseteq \SH{g}$.
    By (1) and (2), every cell $z$ with $c <_\filter z <_\filter s$ is a death cell or a non-death $k$-cell; moving $s,t$ before $c$ breaks no other pair and preserves dimension ordering of non-death cells.
    If $\SH{g} = \SH{\filter}$, then $g$ satisfies (1) and (2) with $\sigma(g) \geq \sigma(\filter) + 2$.
    Otherwise $\card{\SH{g}} > \card{\SH{\filter}}$, and we replace $g$ by its coupled-form representative with the same layers.
    In both cases, height does not increase and the pair strictly increases.
    The last claim follows from \cref{thm:main}.
    \end{proof}

    By \cref{thm:coupled}, \cref{alg:exhaustive} computes $\MH{X}$ by exhaustive search over filters in eager coupled form, built by appending critical cells and shallow pairs to a prefix \texttt{PF}.
    $\textproc{Pairs}(\texttt{PF})$ is the set of pairs $(s,t)$ of cells not in \texttt{PF} with $s$ a facet of $t$, all facets of $s$ in \texttt{PF}, and all facets of $t$ in \texttt{PF} or equal to $s$;
    $\textproc{Crits}(\texttt{PF})$ is the set of cells not in \texttt{PF} whose facets are all in \texttt{PF};
    and $\textproc{Admissible}(c, \texttt{PF}, K)$ is false exactly when the last facet $x$ of $c$ in \texttt{PF} belongs to $K$ and no cofacet of $x$ is in \texttt{PF} (then $(x,c)$ would be a shallow pair).
    While some $k$-cell is missing, it appends either a single $k$-cell or a pair of a $k$-cell and a $(k+1)$-cell; when it appends a single cell, it bans the pairs of $A$, which could have been appended instead.
    It spends polynomial time per filter and visits at most $\prod_d \card{X(d)}!$ filters, as a filter in coupled form is determined by its order within each dimension.
    No polynomial algorithm is expected: by \cref{cor:flat}, deciding whether some filter has a single critical cell is NP-complete~\cite{Tan16}.
    
    \begin{algorithm}[t]
        \caption{Morse height by exhaustive search over filters in eager coupled form.}\label{alg:exhaustive}
        \begin{algorithmic}[1]
        \Require a Lefschetz complex $X$
        \Function{MorseHeight}{$X$}
            \State \Return \Call{MorseHeightRec}{\texttt{[]}, $\emptyset$, $\emptyset$}
        \EndFunction
        \Function{MorseHeightRec}{\texttt{PF}, $K$, $B$} \Comment{$K$: cells inserted alone, $B$: banned pairs}
            \If{\texttt{PF} contains every cell of $X$}
                \State \Return $\height(\texttt{PF})$
            \EndIf
            \State $k \gets$ the minimal dimension of a cell not in \texttt{PF}
            \State $\texttt{Min} \gets \infty$; \quad $A \gets \{(s,t) \in \Call{Pairs}{\texttt{PF}} : \dim s = k\}$
            \ForAll{$(s,t) \in A \setminus B$}\label{line:pairs}
                \State $\texttt{Min} \gets \min\big(\texttt{Min}, \Call{MorseHeightRec}{\texttt{PF+[s,t]}, K, B}\big)$
            \EndFor
            \ForAll{$c \in \Call{Crits}{\texttt{PF}}$ with $\dim c = k$ such that \Call{Admissible}{$c$, \texttt{PF}, $K$}}\label{line:crits}
                \State $\texttt{Min} \gets \min\big(\texttt{Min}, \Call{MorseHeightRec}{\texttt{PF+[c]}, K \cup \{c\}, B \cup A}\big)$
            \EndFor
            \State \Return \texttt{Min}
        \EndFunction
        \end{algorithmic}
    \end{algorithm}

    \begin{theorem}\label{thm:algorithm}
		 \cref{alg:exhaustive} visits every filter in eager coupled form once to~compute~$\MH{X}$.
    \end{theorem}
    	 \begin{proof}
        Each call appends cells, so the recursion terminates. By the definitions of \textproc{Crits} and \textproc{Pairs}, every cell is appended after its facets (in a pair $(s,t)$, $s$ comes immediately before $t$), so each final \texttt{PF} is a cell order given by a filter $\filter$ of $X$.
        Fix such a final call, with final set $K$.
    
        \smallskip
        First, we show that the cells of $\SH{\filter}$ are exactly $X \setminus K$, for the final $K$.
        Every appended pair $(s,t)$ is shallow for $\filter$, since the other facets of $t$ precede $s$ and $t$ immediately follows $s$.
        We show that no $c \in K$ is in a pair of $\SH{\filter}$.
        Let $x$ be the last facet of $c$. If $x$ belongs to an appended pair, $(x,c)$ is not shallow by \cref{lem:two-pairs}(2), and if $x \in K$, \textproc{Admissible} guarantees that $c$ is not the first cofacet of $x$.
        Let $y$ be the first cofacet of $c$.
    	If $y$ is the death cell of an appended pair $(u,y)$, then $u \neq c$ is the last facet of $y$, so $(c,y)$ is not shallow.
    	If $y$ is the birth cell of an appended pair $(y,z)$, then $(c,y)$ is not shallow, since otherwise \cref{lem:diamond}(2) would give a cell strictly between $y$ and $z$, which are consecutive.
    	Finally, if $y \in K$, then $c$ is not its last facet, as otherwise \textproc{Admissible} would be false for $y$.
    
        \smallskip
        Next, we show that $\filter$ is in eager coupled form.
        Condition (1) holds because $\SH{\filter}$ is the set of appended pairs, each added as a consecutive block.
        For (2), non-death cells are appended while $k$ equals their dimension, and $k$ can only increase.
        For (3), a pair $(s,t) \in \SH{\filter}$ violating it for some $c \in K$ would lie in the set $A$ computed when $c$ was appended, so it would be banned and could not have been appended.

        %\smallskip
        Finally, we show that every filter $\filter$ in eager coupled form is reached. Since distinct calls clearly yield distinct filters, this gives exactly one visit.
        Read $\leq_\filter$ from left to right as a sequence of blocks: the pairs of $\SH{\filter}$, which are consecutive by (1), and the single cells in no such pair.
        We show by induction on the number of blocks read, that the recursion can follow this sequence, with \texttt{PF} the cells read so far and $K$ the single cells among them.
        If the next block is a pair $(s,t)$, then $(s,t) \in \textproc{Pairs}(\texttt{PF})$. It is not banned: otherwise some single cell $c$ read earlier would have $(s,t)$ in its set $A$, so $\dim c = \dim s$, contradicting (3).
        If the next block is a single cell $c$, then $c \in \textproc{Crits}(\texttt{PF})$. It is admissible: otherwise its last facet $x$ would be a single cell with no cofacet in \texttt{PF}, so $(x,c)$ would be a shallow pair of $\filter$, contradicting that $x$ is in no pair of $\SH{\filter}$.
        Hence, the output equals $\MH{X}$ by \cref{thm:coupled}.
    \end{proof}
    
    In the following, we use Algorithm~\ref{alg:exhaustive} to give examples of complexes with height $2$ and $3$.
    The Lefschetz complexes on these examples are defined directly using matrices but they are also relevant for geometry, as
    we can associate a CW complex to a matrix:  
    
    \begin{procedure}\label{proc:complex}
        Let $p$ be a prime and $M \in \field_p^{n \times m}$.
        Take one $0$-cell $v$, attach $n$ loops $e_1, \ldots, e_n$ at $v$, and attach $m$ $2$-cells $\ell_1, \ldots, \ell_m$, where $\ell_j$ is glued along the word $e_1^{M_{1j}} \cdots e_n^{M_{nj}}$ (exponents in $\{0, \ldots, p-1\}$).
        The resulting CW complex has $\partial_1 = 0$ and $\partial_2 = M$ over $\field_p$.
    \end{procedure}
    
    The first example is a simple non-regular CW decomposition of the Dunce hat with Morse height $2$. 
    We will use it later to construct a complex with Morse height $3$.
    
    \begin{example}\label{ex:three}
        Let $X$ be the complex given by \cref{proc:complex} for the matrix %$M \in \field_2^{3 \times 3}$ with rows $(1,1,1)$, $(1,1,0)$, $(0,1,1)$, with $1$-cells $a, b, c$ (rows) and $2$-cells $r, s, t$ (columns).
        \[
            M = 
            \begin{pNiceMatrix}[first-row, first-col]
                & r & s & t \\
                a & 1 & 1 & 1 \\
                b & 1 & 1 & 0\\
                c & 0 & 1 & 1
            \end{pNiceMatrix} \in \field_2^{3 \times 3},
        \]
        where $a, b, c$ be the $1$-cells and $r, s, t$ the $2$-cells.
        Let $v$ be the vertex given by the procedure, and consider the filter $v, a, b, c, r, s, t$. 
        Then, its shallow pairs are $(b,r)$ and $(c,s)$, and after cancelling them $(a,t)$ is shallow; hence $\MH{X} \leq 2$. Exhaustive search showed that there is no filter of height smaller than 2, so $\MH{X} = 2$.
    \end{example}
    
    We present now the simplest (non-regular) CW complex with coefficients in $\field_2$ and Morse height three that we could find.
    It is obtained from the Kronecker product of the matrix of \cref{ex:three} with itself.
    To date, we have not found a regular CW complex with Morse height greater than two.
    Whether such a regular complex exists is still open, see \cref{sec:conclusions}.
    
    \begin{example}\label{ex:kronecker}
        Let $Y$ be the complex given by \cref{proc:complex} for $M \otimes M \in \field_2^{9 \times 9}$, where $\otimes$ is the Kronecker product.
        We ignore its $0$-cell and denote its $1$-cells as $e_1, \ldots, e_9$ and $2$-cells as $\ell_1, \ldots, \ell_9$.
        For the filter $e_1, \ldots, e_9, \ell_1, \ldots \ell_9$, we get the boundary matrix
        
        \[
            \begin{pNiceMatrix}[first-row, first-col]
                & \ell_1 & \ell_2 & \ell_3 & \ell_4 & \ell_5 & \ell_6 & \ell_7 & \ell_8 & \ell_9 \\
                e_1 & 1 & 1 & 1 & 1 & 1 & 1 & 1 & 1 & 1 \\
                e_2 & 1 & 1 & 0 & 1 & 1 & 0 & 1 & 1 & 0 \\
                e_3 & 0 & 1 & 1 & 0 & 1 & 1 & 0 & 1 & 1 \\
                e_4 & 1 & 1 & 1 & 1 & 1 & 1 & 0 & 0 & 0 \\
                e_5 & 1 & 1 & 0 & 1 & 1 & 0 & 0 & 0 & 0 \\
                e_6 & 0 & 1 & 1 & 0 & 1 & 1 & 0 & 0 & 0 \\
                e_7 & 0 & 0 & 0 & 1 & 1 & 1 & 1 & 1 & 1 \\
                e_8 & 0 & 0 & 0 & 1 & 1 & 0 & 1 & 1 & 0 \\
                e_9 & 0 & 0 & 0 & 0 & 1 & 1 & 0 & 1 & 1
            \end{pNiceMatrix}.
        \]
        
        After cancelling the first layer, with shallow pairs $(e_5, \ell_1), (e_6, \ell_2), (e_8, \ell_4), (e_9, \ell_5)$, the resulting boundary matrix is
        \[
            \begin{pNiceMatrix}[first-row, first-col]
                & \ell_3 & \ell_6 & \ell_7 & \ell_8 & \ell_9 \\
                e_1 & 1 & 1 & 1 & 1 & 1 \\
                e_2 & 0 & 0 & 1 & 1 & 0 \\
                e_3 & 0 & 0 & 0 & 1 & 1 \\
                e_4 & 1 & 1 & 0 & 0 & 0 \\
                e_7 & 0 & 1 & 0 & 0 & 1
            \end{pNiceMatrix},
        \]
        whose shallow pairs are $(e_2, \ell_7)$, $(e_3, \ell_8)$, $(e_4, \ell_3)$, $(e_7, \ell_6)$. Cancelling them leaves $(e_1, \ell_9)$ as the only shallow pair, 
        so its height is three.
        An exhaustive search over filters in eager coupled form shows that no filter of $Y$ has smaller height, so $\MH{Y} = 3$.
    \end{example}
    
    \begin{remark}
        The implementation of Algorithm~\ref{alg:exhaustive} and the computations used in this paper can be found in this repository\footnote{\url{https://anonymous.4open.science/r/morse_height-D673/}}.
        With this code, Example 4.7 checks 28 filters in well under a millisecond. 
        Example 3.7 checks 5798912 in 19 seconds, and Example 4.8 check $5.9 \times 10^{10}$ filters and takes roughly 40 hours.
    \end{remark}

\section{Complexes with arbitrarily large Morse height}\label{sec:arbitrary-height}
    The examples of \cref{sec:search} have Morse height at most three over $\field_2$.
    We now show that, over larger fields, the Morse height can be arbitrarily large.
    This proof is analytical, and does not require exhaustive search of filters.

    \smallskip
    A matrix $M \in \field^{n \times n}$ has \emph{no zero minors} if every square submatrix of $M$, including every entry, has non-zero determinant.
    We write $X_M$ for the Lefschetz complex with $1$-cells $e_1, \ldots, e_n$, $2$-cells as $\ell_1, \ldots, \ell_n$, and incidences $\bmap(e_i, \ell_j) = M_{ij}$.
    In this section, $X_M$ will always be accompanied by the same filter, $\mathfrak{f}$, given by the order $e_1, \ldots, e_n, \ell_1, \ldots, \ell_n$.
    $X_M$ can be seen as the Lefschetz complex of the CW complex given by \cref{proc:complex} with its vertex, which does not affect any statement below.
    
    \begin{lemma}\label{lem:no-zero-minors}
        Let $M \in \field^{n \times n}$ have no zero minors.
        \begin{enumerate}[(1)]
            \item Every combinatorial gradient of $X_M$ has at most one vector.
            \item For every vector $(e_r, \ell_c)$, we have $\quot{X_M}{(e_r, \ell_c)} = X_{M'}$, where $M'$ has rows $i \neq r$, columns $j \neq c$, and entries $M'_{ij} = M_{ij} - M_{rc}^{-1} M_{ic} M_{rj}$; moreover, $M'$ has no zero minors.
        \end{enumerate}
    \end{lemma}
    \begin{proof}
        (1) Since $M$ has no zero minors, it has no zero entries. 
        Hence, every $1$-cell in $X_M$ is a facet of every $2$-cell.
        If a gradient $V$ had two vectors $(e, \ell) \neq (e', \ell')$, then $\ell, e', \ell', e, \ell$ would be a non-trivial loop of regular paths: $e'$ is a facet of $\ell$ with $(e', \ell) \notin V$, $(e', \ell') \in V$, $e$ is a facet of $\ell'$ with $(e, \ell') \notin V$, and $(e, \ell) \in V$.

        \smallskip
        (2) The formula for $M'$ is \cref{def:cancellation} with $s = e_r$ and $t = \ell_c$.
        Let $I$ and $J$ be sets of $k \geq 1$ rows and columns of $M'$.
        To see that $M'$ has no zero minor, we first move row $r$ and column $c$ of $M[\{r\} \cup I, \{c\} \cup J]$ to the first position.
        Recall that this only changes the sign of the determinant. 
        Now, the Schur determinant formula (see \cref{lem:Schur}) tells us that
        $\det \left(\begin{smallmatrix} a & u \\ w & D \end{smallmatrix}\right) = a \det(D - a^{-1} w u)$, 
        so we get
        \[
            \det M[\{r\} \cup I, \{c\} \cup J] = \pm M_{rc} \det M'[I,J].
        \]
        We already know that the left-hand side is non-zero, and hence so is $\det M'[I,J]$.
    \end{proof}
    \begin{theorem}\label{thm:arbitrary-height}
        Let $M \in \field^{n \times n}$ have no zero minors.
        Then every filter of $X_M$ has height $n$, and each of its layers consists of a single shallow pair.
        In particular, $\MH{X_M} = n$.
    \end{theorem}
    \begin{proof}
        By induction on $n$; for $n = 0$, $X_M$ is boundaryless.
        Let $n \geq 1$ and let $\filter$ be a filter of $X_M$.
        Since $X_M$ is not boundaryless, $\SH{\filter}$ is a non-empty combinatorial gradient (\cref{pro:shallow-gradient}), so it consists of a single pair $\varphi$ by \cref{lem:no-zero-minors}(1).
        By \cref{lem:shallow-gradient} and \cref{lem:no-zero-minors}(2), $\filter$ restricts to a filter of $\quot{X_M}{\varphi} = X_{M'}$, where $M'$ is an $(n-1) \times (n-1)$ matrix with no zero minors.
        Then, the first layer of $\filter$ is formed just by $\varphi$, and applying the first step of $\cref{proc:layers}$ to $\filter$ gives $X_{M'}$.
        By the induction hypothesis, $\cref{proc:layers}$ applied to $X_{M'}$ gives $n-1$ layers, each of them formed by a single shallow pair.
        Hence, $\filter$ has $n$ layers, each of them is formed by a single shallow pair as well.
        Finally, $\MH{X_M} = n$ by \cref{thm:main}.
    \end{proof}
    Matrices with no zero minors are well known in coding theory, where they are named \emph{full superregular} matrices.
    In particular, $n \times n$ full superregular matrices can be created using Cauchy matrices over fields with at least $2n$ elements~\cite{RoLe89}.
    \begin{proposition}[\cite{RoLe89}]\label{pro:cauchy}
        Let $x_1, \ldots, x_n, y_1, \ldots, y_n$ be $2n$ distinct elements of \field.
        Then the matrix $M \in \field^{n \times n}$ with $M_{ij} = (x_i - y_j)^{-1}$ has no zero minors.
    \end{proposition}

\section{Conclusions and future work}\label{sec:conclusions}
    We have introduced the concept of Morse height, an invariant of a complex indicating how far it is from admitting a perfect Morse function.
    The main result is that we do not need to consider all Morse functions to find it, but only \emph{filters}, and in fact only filters in eager coupled form.
    We provide an algorithm to generate all filters in eager coupled form, and show that it can calculate the Morse height of small complexes.
    We also prove that there are complexes with Morse height, $n$, for coefficients in a field with at least $2n$ elements, so the invariant gives more information than simply pointing out the existence of a perfect Morse function.
    This article is the starting point of an interesting research program:
    \begin{itemize}
        \item Is it true that regular complexes cannot have Morse height greater than two? We find none in an preliminary experiment on the library \cite{BeLu14}.
        \item The height of a filter coincides with the height of its depth poset~\cite{ELMS26}, and there are results explaining how depth posets changes under transpositions of cells~\cite{ELMSZ26}.
        Can we define new heuristics to find perfect Morse functions decreasing the height of the depth posets? Can these insights be combined with searching directly over gradients?
        \item What is the maximum height for a specific field, e.g. $\field_2$? Can we define complexes with arbitrarily large Morse height for a fixed field, e.g. $\mathbb{Q}$?
    \end{itemize}

%%%%%%%%%%%%%%%%%%%%%%%%%%%

%% AI statement required by the SoCG 2027 AI policy (placed just below the references).
%% TODO(authors): check that this description is accurate and complete.
\section*{AI Statement}
    The authors used Claude Opus 5.5, an AI assistant, in the preparation of this paper: to condense a longer manuscript to the conference length limit, to identify gaps in the proofs and propose corrections, and to weaken the hypotheses of the main results. It was also used to review the accompanying code and to generate unit tests for it. All AI-assisted content, including proofs, corrections and tests, was checked by the authors, who take full responsibility for the paper.

\appendix
\section{Minor lemmas}\label{app:proofs}
    In this appendix, we give alternative proofs of the lemmas in \cref{sec:shallow}, so the interested reader doesn't need to refer to \cite{ELMS26}. 
    We also include the version of the Schur determinant formula that we have used.

    \begin{named}{Lemma~\ref{lem:diamond}}
    Let $r$ be a facet of $s$ and $s$ a facet of $t$.
    \begin{enumerate}[(1)]
        \item If $(s,t) \in \SH{\filter}$, there is a cofacet $u \neq s$ of $r$ that is a facet of $t$, and $r <_\filter u <_\filter s$.
        \item If $(r,s) \in \SH{\filter}$, there is a cofacet $u \neq s$ of $r$ that is a facet of $t$, and $s <_\filter u <_\filter t$.
    \end{enumerate}
    \end{named}
    \begin{proof}
        Since $\sum_{u} \bmap(u,t)\,\bmap(r,u) = 0$ and the term $u = s$ is non-zero, there is $u \neq s$ that is a cofacet of $r$ and a facet of $t$, so $r <_\filter u <_\filter t$.
        In (1), $u <_\filter s$ because $s$ is the last facet of $t$; in (2), $s <_\filter u$ because $s$ is the first cofacet of $r$.
    \end{proof}
    
    \begin{named}{Lemma~\ref{lem:two-pairs}}
      Let $\filter$ be a filter of $X$ and $\varphi = (s,t) \in \SH{\filter}$. Then:
        \begin{enumerate}[(1)]
            \item $\rest{\filter}{\quot{X}{\varphi}}$ is a filter of $\quot{X}{\varphi}$.
        \end{enumerate}
        If, moreover, $\psi = (a,b) \in \SH{\filter}$ and $\psi \neq \varphi$, then:
        \begin{enumerate}[(1)]\setcounter{enumi}{1}
            \item $\varphi$ and $\psi$ have no common cell;
            \item $\psi$ is a shallow pair of $\rest{\filter}{\quot{X}{\varphi}}$; and
            \item cancelling $\varphi$ and then $\psi$ gives the same complex as cancelling $\psi$ and then $\varphi$.
        \end{enumerate}
    \end{named}

    \begin{proof}
        Write $<$ for $<_\filter$, $\lambda \coloneqq \bmap(s,t)^{-1}$, and $\bmapp$ for the incidence map of $\quot{X}{\varphi}$.
        Recall that every facet $x \neq s$ of $t$ satisfies $x < s$, and every cofacet $y \neq t$ of $s$ satisfies $t < y$.
        
        \smallskip
        (1) Let $\bmapp(x,y) \neq 0$. If $\bmap(x,y) \neq 0$, then $x < y$. Otherwise, $x \neq s$ is a facet of $t$ and $y \neq t$ a cofacet of $s$, so $x < s < t < y$.

        \smallskip
        (2) If $s = a$, then $t$ and $b$ are both the cofacet of $s$ with the lowest value, so $\varphi = \psi$; similarly if $t = b$.
        If $s = b$, then $a$ is a facet of $s$ and $(s,t)$ is shallow, so \cref{lem:diamond}(1) gives a cofacet $u \neq s$ of $a$ with $u < s$, contradicting that $s = b$ is the first cofacet of $a$.
        If $t = a$, then $(s,t)$ is shallow and $t$ is a facet of $b$, so \cref{lem:diamond}(2) gives a facet $u \neq t$ of $b$ with $t < u$, contradicting that $t = a$ is the last facet of $b$.

        \smallskip
        (3) We first note that $\bmap(s,b)\, \bmap(a,t) = 0$, since otherwise $a \neq s$ would be a facet of $t$, so $a < s$, and $s \neq a$ would be a facet of $b$, so $s < a$.
        Hence $\bmapp(a,b) = \bmap(a,b) \neq 0$.
        Let $x \neq a$ be a facet of $b$ in $\quot{X}{\varphi}$. If $\bmap(x,b) \neq 0$, then $x < a$. Otherwise, $s$ is a facet of $b$ and $x \neq s$ a facet of $t$, so $x < s < a$.
        Let $y \neq b$ be a cofacet of $a$ in $\quot{X}{\varphi}$. If $\bmap(a,y) \neq 0$, then $b < y$. Otherwise, $a$ is a facet of $t \neq b$ and $y \neq t$ a cofacet of $s$, so $b < t < y$.

        \smallskip
        (4) Both orders remove the same cells. Let $\mu \coloneqq \bmap(a,b)^{-1} = \bmapp(a,b)^{-1}$.
        Cancelling $\varphi$ and then $\psi$ gives the incidence
        \[
            \bmap(x,y) - \lambda\,\bmap(s,y)\bmap(x,t) - \mu\,\big(\bmap(a,y) - \lambda\,\bmap(s,y)\bmap(a,t)\big)\big(\bmap(x,b) - \lambda\,\bmap(s,b)\bmap(x,t)\big)
        \]
        between the remaining cells $y$ and $x$.
        Expanding and using $\bmap(s,b)\bmap(a,t) = 0$, this is
        \[
            \bmap(x,y) - \lambda\,\bmap(s,y)\bmap(x,t) - \mu\,\bmap(a,y)\bmap(x,b) + \lambda\mu\,\big(\bmap(a,y)\bmap(s,b)\bmap(x,t) + \bmap(s,y)\bmap(a,t)\bmap(x,b)\big),
        \]
        which is symmetric under exchanging $(\varphi, \lambda)$ and $(\psi, \mu)$.
    \end{proof}
    
    \begin{named}{Lemma~\ref{lem:exchange}}
        Let $\alpha$ and $\beta$ be shallow sequences of $(X, \filter)$ whose sets of pairs $A$ and $B$ satisfy $A \subseteq B$.
        Then there exists a shallow sequence of $(X,\filter)$ formed by $\alpha$ followed by an ordering of $B \setminus A$, which ends at the same complex as $\beta$.
        In particular, the complex obtained from a shallow sequence only depends on its set of pairs $B$; we denote it by $\quot{X}{B}$.
    \end{named}
    \begin{proof}[Proof of \cref{lem:exchange}]
        By induction on $\card{A}$; for $A = \emptyset$ we take $\beta$ itself.
        Let $\alpha = (\alpha_1, \ldots, \alpha_k)$ and $\beta = (\beta_1, \ldots, \beta_r)$, let $\beta_j = \alpha_1$, and let $Z_i$ be the complex obtained after cancelling $\beta_1, \ldots, \beta_i$.
        Since $\alpha_1$ is shallow in $Z_0 = X$, and $\beta_{i+1} \neq \alpha_1$ is shallow in $Z_i$ for $i+1 < j$, \cref{lem:two-pairs}(3) shows inductively that $\alpha_1$ is shallow in $Z_i$ for every $i < j$.
        So $\alpha_1$ and $\beta_{j-1}$ are both shallow in $Z_{j-2}$, and by \cref{lem:two-pairs}(3) and~(4), exchanging them in $\beta$ gives a shallow sequence through the same complexes, except $Z_{j-1}$.
        Repeating this, we obtain a shallow sequence $(\alpha_1, \beta')$ with the same final complex as $\beta$, where $\beta'$ is an ordering of $B \setminus \{\alpha_1\}$.
        Now $(\alpha_2, \ldots, \alpha_k)$ and $\beta'$ are shallow sequences of $\quot{X}{\alpha_1}$ with the restricted filter, and their sets of pairs satisfy $A \setminus \{\alpha_1\} \subseteq B \setminus \{\alpha_1\}$, so we conclude by induction.
        The last statement is the case $A = B$.
    \end{proof}

    \begin{named}{Lemma~\ref{lem:shallow-gradient}}
       Let $V \subseteq \SH{\filter}$. Every ordering of $V$ is a shallow sequence, $\quot{X}{V}$ is the Morse complex of $V$, $\rest{\filter}{\quot{X}{V}}$ is a filter, and $\SH{\filter} \setminus V \subseteq \SH{\rest{\filter}{\quot{X}{V}}}$.
    \end{named}
    \begin{proof}
        By \cref{lem:two-pairs}(1) and~(3), after cancelling $\varphi \in V$ the filter restricts to a filter for which all pairs of $\SH{\filter} \setminus \{\varphi\}$ are shallow; we conclude by induction on $\card{V}$.
        Since $V$ is a gradient (\cref{pro:shallow-gradient}), $\quot{X}{V}$ is its Morse complex by \cref{thm:morse-complex}.
    \end{proof}
    The following lemma is a well-known result of linear algebra.
    \begin{lemma}[{\cite[Section~0.8.5]{HoJo13}}]\label{lem:Schur}
        Let $A \in \field^{k \times k}$ and let $A_{pq} \neq 0$.
        Let $A'$ be the $(k-1) \times (k-1)$ matrix with rows $i \neq p$, columns $j \neq q$, and entries $A'_{ij} = A_{ij} - A_{pq}^{-1} A_{iq} A_{pj}$.
        Then $\det A = (-1)^{p+q} A_{pq} \det A'$.
    \end{lemma}
\end{document}